\documentclass[10pt]{article}
\usepackage[a4paper,left=3cm,right=3cm,bottom=3cm]{geometry}
\usepackage[utf8]{inputenc}
\usepackage[T1]{fontenc}
\usepackage{authblk}
\usepackage{amsmath, amssymb,amsthm}
\usepackage{booktabs}
\usepackage[dvipsnames]{xcolor}
\usepackage{hyperref}
\usepackage{bm}
\usepackage{comment}
\usepackage{soul}

\definecolor{cb-yellow}{RGB}{221,170,51}
\definecolor{cb-red} {RGB}{187,85,102}
\definecolor{cb-teal}{RGB}{0,153,136}
\definecolor{cb-blue} {RGB}{0,68,136}
\definecolor{cb-green}{RGB}{17,119,51}
\definecolor{cb-purple} {RGB}{170,68,153}
\definecolor{cb-palegrey} {RGB}{221,221,221}

\hypersetup{
  pdfauthor={Harrington, Jamneshan, Jiang, Keller-Ressel, Maggs, Wiesmann},
  pdftitle={GHOST},
  pdfsubject={},
  pdfkeywords={},
    colorlinks=true,
    linkcolor=cb-red,
    filecolor=magenta,      
    urlcolor=cb-blue,
    citecolor=cb-green,
}

\usepackage{url}
\usepackage{bm}
\usepackage{comment}

\usepackage{graphicx}
\usepackage{enumerate}
\usepackage{algorithm}
\usepackage{caption}
\usepackage{mathtools}
\usepackage{todonotes}

\usepackage[backend=biber,style=alphabetic,maxnames=5,isbn=false,url=false]{biblatex}
\AtBeginBibliography{\small}

\newtheorem{thm}{Theorem}[section]

\newtheorem{lem}[thm]{Lemma}
\newtheorem{prop}[thm]{Proposition}
\theoremstyle{definition}

\theoremstyle{remark}
\newtheorem{rem}[thm]{Remark}
\numberwithin{equation}{section}

\newcommand{\E}[1]{\mathbb{E}\left[#1\right]}

\newcommand{\Cov}[2]{\mathrm{Cov}\left[#1,#2\right]}

\newcommand{\RR}{\mathbb{R}}
\newcommand{\Rplus}{\mathbb{R}_{\ge 0}}

\newcommand{\PP}{\mathbb{P}}

\newcommand{\NN}{\mathbb{N}}

\newcommand{\EE}{\mathbb{E}}

\newcommand{\cD}{\mathcal{D}}
\newcommand{\cE}{\mathcal{E}}

\newcommand{\cL}{\mathcal{L}}
\newcommand{\cN}{\mathcal{N}}
\newcommand{\cS}{\mathcal{S}}
\newcommand{\cR}{\mathcal{R}}

\newcommand{\cO}{\mathcal{O}}

\newcommand{\set}[1]{\left\{#1\right\}}

\newcommand{\im}{\mathrm{im}}

\renewcommand{\div}{\mathrm{div}}

\newcommand{\sd}{\operatorname{sd}}

\newcommand{\bP}{\mathbf{P}}
\newcommand{\bC}{\mathbf{C}}
\newcommand{\bD}{\mathbf{D}}
\newcommand{\bB}{\mathbf{B}}
\newcommand{\bJ}{\mathbf{J}}

\newcommand{\bv}{\mathbf{v}}

\newcommand{\bV}{\mathbf{V}}
\newcommand{\bef}{\mathbf{f}}
\newcommand{\bg}{\mathbf{g}}

\newcommand{\Id}{\mathbf{Id}}
\newcommand{\bone}{\mathbf{1}}
\newcommand{\bH}{\mathbf{H}}
\newcommand{\bem}{\mathbf{m}}
\newcommand{\bL}{\mathbf{L}}
\newcommand{\bI}{\mathbf{I}}
\newcommand{\bZ}{\mathbf{Z}}
\newcommand{\bE}{\mathbf{E}}
\newcommand{\bphi}{\bm{\phi}}
\newcommand{\bpsi}{\bm{\psi}}
\newcommand{\bXi}{\bm{\Xi}}
\newcommand{\bQ}{\mathbf{Q}}

\newcommand{\bM}{\mathbf{M}}
\newcommand{\bW}{\mathbf{W}}

\newcommand{\bh}{\mathbf{h}}

\newcommand{\bX}{\mathbf{X}}
\newcommand{\bG}{\mathbf{G}}
\newcommand{\bK}{\mathbf{K}}
\newcommand{\bA}{\mathbf{A}}

\DeclareMathOperator*{\argmin}{argmin}

\title{\bf GHOST: Gene-regulation and Homeostasis in Optimal Single-cell Transport}
\author{Heather A. Harrington, Asgar Jamneshan, Leyi Jiang, Martin Keller-Ressel, Kelly Maggs, and Maximilian Wiesmann}
\date{}

\begin{document}

\maketitle

\begin{abstract}
    We infer evolutionary dynamics for cell populations in homeostasis from single time-snapshot data modeled as transport plans of Markov processes.  Additional biological input is provided by a gene regulatory network. Consistency with its regulatory relations constrains the dynamics of the inferred transport plan. Combined with the principle of least effort this is encoded in a discrete optimal transport problem with equal marginals. No assumption on a pre-specified SDE model is being made: the underlying process is Markovian with transitions determined by the transport plan. On a simulated Waddington landscape, we use a Hodge decomposition to distinguish cyclic motion from branching towards two terminal cell fates. In human dermal fibroblasts, GHOST recovers the known direction of cell-cycle progression in the first two principal components, using only the signs of RNA splicing and decay as regulatory input.
\end{abstract}

\section{Introduction}

A central problem in single-cell data analysis is estimating cell dynamics from snapshot gene expression data \cite{weinreb18}. 
A single-cell experiment samples a population of cells, each characterized by a set of \textit{observables}, such as RNA molecule counts. 
Often samples are collected at multiple time points during biological transitions, such as embryonic development or disease \cite{schiebinger19, bergen20}. 
We study cell populations at baseline or homeostasis, where the distribution of cell states remains unchanged over time despite ongoing cellular evolutionary dynamics (e.g.\ differentiation, branching, cycling etc.) which governs cell fate. 
We infer non-trivial dynamics from a single snapshot using optimal transport,
bypassing the need for a predefined parametric differential equation model or multiple time points \cite{pmlr-v48-hashimoto16, schiebinger19,lavenant24}.

Our model incorporates three principles: homeostasis, least effort and regulatory consistency. 
First, we model homeostasis by a Markov process whose transition rule is a measure-preserving transport plan.
To model cell birth and death we include a ``nirvana state'' that accommodates both open and closed systems \cite{moran58}. Second, we assume that cells can change their gene expression gradually, which translates into minimizing transport distance in the state space. Third, we require cell dynamics to be consistent with known regulatory relationships between observables. For example, unspliced molecules positively regulate the abundance of their spliced counterparts of the corresponding gene \cite{lamanno18}. We encode such directional relationships as prescribed signs of interactions between observables. 

These principles give rise to a measure-preserving optimal transport (OT) problem of potentially broader interest. Stationarity alone is not sufficient to uniquely determine the underlying dynamics. Classically, equal-marginal OT under a symmetric, non-negative dissimilarity with zero diagonal admits a trivial solution. To break this degeneracy, we require transitions between states to align with prescribed signed relationships between observables. 

To accommodate nonlinear dynamics, we use a discrete-time Markov kernel. In the spirit of Koopman operator theory, we exploit the linearity of the discrete-difference Markov operator on observables, which gives the expected one-step change of an observable along the Markov process. Adapting Galerkin-based techniques \cite{Williams2015,klus2020}, we project this operator onto the span of observables to extract pairwise interactions from a transport plan (forward problem).
We exploit the linear dependence of these interactions on the transport plan by incorporating them directly into the transport cost 
to infer dynamics consistent with the prescribed signed relationships (backward problem). Hence, relational consistency enters the objective as a linear functional of the transport plan, producing an asymmetric transport cost and a non-trivial optimization problem over equal marginals. Solving this problem yields a transport plan whose induced Markov kernel estimates the discrete-difference operator and observable interactions of the stationary dynamics. This formulation preserves the convex structure of Kantorovich duality \cite{villani_optimal_2009}. In practice, observables exhibit high correlations, meaning that estimating interaction terms directly is either highly sensitive (stability) or non-unique (identifiability). To ensure reliable inference on real data, we address stability and identifiability by truncating to leading spectral modes of the observable Gram matrix and selecting minimum-norm estimates that satisfy variational criteria.

Furthermore, we also aim to distinguish different cell population dynamics, such as periodic cycling, differentiation (commitment toward terminal cell fates), and branching (splitting into distinct cell fates).
Specifically, the resulting transition kernel induces a log-odds edge flow across states following the Markov-chain construction of \cite{Jiang2009Hodge}. Applying discrete Hodge theory \cite{lim2020hodge} decomposes this flow into orthogonal gradient and divergence-free components, providing a principled topological decomposition, which allows us to separate acyclic branching trajectories from cycles.

We implement this mathematical framework in the python package \textbf{G}ene-regulation and \textbf{H}om-eostasis in \textbf{O}ptimal \textbf{S}ingle-cell \textbf{T}ransport (\textsc{GHOST}). 
We showcase GHOST on simulated and real-world data.
In synthetic closed and open systems, such as a Lima\c{c}on and a semi-annulus, we recover non-linear flow in the state space as a proof-of-concept. On a simulated Waddington branching landscape, Hodge decomposition separates cyclic motion from branching into the two terminals of fate differentiation. Finally, in a closed population of cycling human dermal fibroblasts \cite{Capolupo2022}, using only spliced and unspliced regulatory signs, GHOST recovers the true cell-cycle orientation and then estimates interaction terms consistent with expected regulatory relations between S and G2M cell cycle phases as validated in the literature \cite{lederer2024, maggs2025topology}.

\paragraph{Related work.} Optimal transport has been used extensively in single-cell trajectory inference, primarily to interpolate between distributions observed at multiple time points \cite{pmlr-v48-hashimoto16, schiebinger19,lavenant24}. 
Closer to our setting, StationaryOT~\cite{zhang21} uses estimated growth and loss rates to re-weight a steady-state snapshot into separate marginals and can incorporate RNA velocity into the transport cost to orient transitions. GHOST instead retains equal marginals and uses regulatory relationships to orient transport.

A complementary approach to estimating cell dynamics is to use linear differential equations, whose interaction terms are interpreted as regulatory relations. RNA velocity and its extensions estimate transcriptional dynamics from unspliced and spliced RNA counts using kinetic models  \cite{lamanno18,bergen20}, whose limitations are well documented \cite{Gorin2022RNAVelocity}. Recent work combines linear differential equation models with optimal transport \cite{jiang24}, including the estimation of Ornstein--Uhlenbeck dynamics \cite{pmlr-v261-zhang24a}. 
Our covariance formulation of interaction terms is closely related to \cite{Ramirez2026STICCC}, which also uses correlations between known regulators to infer dynamics without optimal transport. 
In GHOST, these interaction terms directly inform the optimization over discrete-time Markov processes.

Hodge theory has previously been applied to single-cell dynamics. 
Su et al.~\cite{Su2024HodgeVelocity} apply discrete exterior calculus to RNA
velocity fields, and ddHodge~\cite{Maehara2025ddHodge} uses Hodge theory
to reconstruct and analyze cell-state vector fields. 
Our approach applies graph Hodge decomposition directly to the edge flow induced by the inferred Markov kernel.

\paragraph{Acknowledgements} We thank Sandra Scharaw for helpful discussions on cell differentiation and single-cell transcriptomics.
H.A.H and K.M. are members of the EPSRC International Centre-to-Centre Collaboration grant EP$\backslash$Z531224$\backslash$1 and Erlangen Programme for AI hub EP$\backslash$Y028872$\backslash$1.  A.J. acknowledges support from the Deutsche Forschungsgemeinschaft (DFG, German Research Foundation) via the Heisenberg Grant -- 547294463 and its Excellence Strategy -- EXC-2047 -- 390685813.

\paragraph{AI statement} This manuscript is written by us, the authors, without the help of LLMs. The ideas of this project have evolved from discussions among subgroups of us since Spring 2025. In later stages of the project, LLMs were used to search for relevant literature, to assist with generating the code, formatting figures and formatting the tables in Appendix A. All LLM reference and code outputs were checked manually by the authors. Shortly before the submission to the arXiv preprint server, we asked an LLM to provide a critical and concise referee report. It found a few minor issues that we fixed ourselves.

\paragraph{Organization of the paper} In Section \ref{sec:model}, we outline the background and theory of our method. 
We start in Section~\ref{sec:cell-evolution-transport-plans} by modeling homeostatic cell evolution via stationary Markov processes and transport plans. 
In Section \ref{sec:forward-part}, we derive interaction terms between observables from a transport plan via the Galerkin projection of the discrete-time generator. 
Then, in Section~\ref{sec:backward-part}, we incorporate signed regulatory relations into an asymmetric optimal transport cost to infer transport plans. 
Section~\ref{sec:workflow-implementation} gives details of the implementation, including the finite-state formulation, the dual problem, and the Hodge decomposition of the log-odds flow. 
In Section~\ref{sec:experiments}, we demonstrate the method on synthetic and simulated examples in Section \ref{sec:synthetic} and then on real-world cell cycle data in Section \ref{sec:cell-cycle}.
Finally, Section~\ref{sec:discussion} discusses limitations and future directions.

\section{Model}
\label{sec:model}

\subsection{Describing cell evolution by transport plans} \label{sec:cell-evolution-transport-plans}
In our model, cell states are represented as points $x$ in a topological space\footnote{To apply standard results from probability theory, it should be assumed that $\cS$ is a \emph{Polish space}, i.e.\ a topological space admitting a separable and complete metrization; see \cite[Ch.~A1]{Kallenberg1997}} $\cS$, the \emph{state space} of the model. The trajectory of a representative cell is modeled by a discrete-time \emph{Markov process} $X = (X_t)_{t \in \NN}$ taking values in $\cS$. We assume that the biological system described by $X$ is in \emph{homeostasis}. That is, while individual cells continue to evolve from state to state, the overall distribution of cell states within the considered biological system remains constant over time. 
An open system may be modeled in this context by introducing a \emph{nirvana state} $x^\dagger\in\cS$. Transitioning from/to nirvana represents cell birth/death; homeostasis then implies a constant turnover. 

We write $\mu$ for the measure on $\cS$ describing this steady state and note that $\mu$ must be a stationary measure for the Markov process $X$, i.e.\ for any measurable subset $A$ of $\cS$,
\begin{equation}\label{eq:marginal}
\PP(X_t \in A) = \mu(A) \qquad \forall\;t \in \NN.
\end{equation}
The quantity $\mu(A)$ represents the proportion of cells in states $x \in A$ at any given time. In the inference step of our method (described in Section~\ref{sec:workflow-implementation} in detail), we will take $\mu$ to be the empirical measure.

Let $\Pi(\mu, \mu)$ be the set of all probability measures on the product $\cS \times \cS$ with both marginals given by $\mu$. We call the elements $\pi \in \Pi(\mu, \mu)$ \textit{transport plans} from $\mu$ to itself. These plans represent the \textit{joint probabilities} 
$$\pi(A,B) = \PP(X_t \in A\;\wedge X_{t+1} \in B),$$
consistent with the marginal conditions \eqref{eq:marginal}. Thus, in our model, $\pi(A,B)$ represents the joint probability of a cell being in a state from $A$ at time $t$ and then changing to a state from $B$ in a given time-step of the Markov process $X$. By the disintegration theorem (see \cite[Thm.~8.5]{Kallenberg1997}), there exists a Markov kernel $p(x,B)$, such that 
\[\pi(A, B) = \int_A p(x,B) \mu(dx) .\]
Thus, in our model $p(x,B)$ is the conditional probability of a cell in state $x \in \cS$ changing to a state $y \in B$ in a given time-step. We remark that with this interpretation $p(x,B)$ can be considered a ``randomized vector field'' encoding the evolutionary bias present in state $x$.

\subsection{Interaction terms of transport plans} \label{sec:forward-part}

\paragraph{Discrete-time generator.} In practice, we generally only have access to the cell state space $\mathcal{S}$ via a  set $\cD$ (also called dictionary) of biological \textit{observables}, i.e.\ $\cD = \{v_1,\dots,v_n\}$ for measurable functions $v_i : \mathcal{S} \to \RR$ with $v_i\in L^2(\mathcal{S},\RR)$. To simplify notation, we may arrange them into a vector
\begin{equation*}
    \bv = \begin{bmatrix}
        v_1 & \cdots & v_n 
    \end{bmatrix}^\top : \cS \to \RR^n.
\end{equation*} These observables can be gene expression levels, counts of spliced/unspliced mRNA transcripts, or other experimental measurements of biological relevance. The key idea in this paper is to evaluate whether a given Markov process $X_t$ is biologically valid via the dynamic relationships it encodes between observables. 

To describe such relationships, we take the approach common to the family of dynamic mode decomposition (DMD) methods \cite{Williams2015}. There, one studies the linear operators on function space associated to a process $X$ rather than the process itself. In particular, we study the \textit{discrete-time Koopman operator}
\begin{equation*}
    \mathcal{K}_\pi : L^2(\cS, \mu) \to L^2(\cS,\mu); \; \; \; \; \; \mathcal{K}_\pi f(x) := \EE_{\pi} [ f(X_{t+1})\mid X_t = x]
\end{equation*}
and the \textit{discrete-time generator}
\begin{equation*}
    \mathcal{L}_\pi : L^2(\cS, \mu) \to L^2(\cS,\mu); \; \; \; \; \; \mathcal{L}_\pi f(x) := \EE_{\pi}[ f(X_{t+1}) - f(X_{t}) \mid X_t = x]
\end{equation*} 
of a given process $X_t$, i.e.\ the expected discrete-time derivative operator on functions. We emphasize that both operators depend on the transport plan $\pi$. For any given $f \in L^2(X,\mu)$, the discrete-time generator describes the drift term in the stochastic difference equation
\begin{equation} \label{eq:stochastic-diff-function}
    f(X_{t+1}) - f(X_t) = \mathcal{L}_\pi f (X_t) + \xi_{t+1}.
\end{equation} Note that the noise term satisfies $\EE[\xi_{t+1} \mid X_t ] = 0$ by construction.

\paragraph{From dynamics to regulatory relations.} 

To incorporate regulatory relations into the cost of a transport plan, we first express the interactions between observables in terms of $\pi$ and its generator $\mathcal{L}_\pi$.\par

We start by approximating $\mathcal{L}_\pi$ by a matrix $\bA(\pi) \in \RR^{n \times n}$ via minimizing the objective function
\begin{equation*} 
    \bA(\pi) = \underset{\bA\in \RR^{n\times n}}{\mathrm{argmin}}~\sum_i \Big\lVert \mathcal{L}_\pi v_i - \sum_{j} \mathbf{A}_{ij} v_j \Big\rVert^2_{L_2(\mu)}. 
\end{equation*} Any minimizer of the above will satisfy the orthogonal projection formula $P_H \mathcal{L}_\pi \bv = \bA(\pi) \bv$ where $H = \text{span}(\cD) \subset L^2(\cS,\mu)$ and $P_H$ is the projection operator. Define matrices
\begin{equation} \label{eq:galerkin-matrices}
    \bM(\pi) := \big[ \langle \mathcal{L}_\pi v_i, v_j \rangle_{L^2(\mu)} \big]_{ij}~, \hspace{2em} \bG := \big[ \langle v_i, v_j \rangle \big]_{ij}  \hspace{2em} \text{and} \hspace{2em} \hat{\bA}(\pi) = \bM(\pi) \bG^+
\end{equation} where $\bG^+$ is the Moore--Penrose pseudoinverse. These constructions satisfy
\begin{equation}  \label{eq:ideal-interactions}
    P_H \mathcal{L}_\pi v_i = \sum_{j} \big(\hat{\bA}(\pi)\big)_{ij} v_j = [ \hat{\bA}(\pi)\bv ]_{i}
\end{equation} for all observables. We thus interpret the \textit{interaction terms} $\big( \hat{\bA}(\pi) \big)_{ij}$ as estimates of the expected contribution of observable $v_j$ to the discrete-time difference of observable $v_i$ over one step in $X$.

We refer to the matrix $\hat{\bA}(\pi)$ as the (transposed) \textit{Galerkin matrix} of $P_H \mathcal{L}_\pi$ on observable space. Indeed, its transpose $\hat{\bA}(\pi)^\top$ is the matrix representation of $P_H \mathcal{L}_\pi$ in the sense that for an arbitrary function $f = c^\top \bv$ in $H$, we have
\begin{equation*}
     P_H \mathcal{L}_\pi (f) = P_H \mathcal{L}_\pi (c^\top \bv) = \sum_i c_i P_H \mathcal{L}_\pi v_i = (c^\top \hat{\bA}(\pi) \bv) = (\hat{\bA}(\pi)^\top c)^\top (\bv).
\end{equation*} It is the unique such matrix representation in the case that $\mathcal{D}$ forms a basis; in the case that $\cD$ is linearly dependent, then $\hat{\bA}(\pi)$ satisfies
\begin{equation} \label{eq:universal-prop}
    P_H\cL_\pi \bv = \bA \bv \Rightarrow \lVert \hat{\bA}(\pi) \rVert_F \leq \lVert \bA \rVert_F.
\end{equation} 
Using Equation \eqref{eq:stochastic-diff-function}, all observables can be assembled into a multi-variable stochastic difference equation
\begin{equation*}
    \mathbf{v}(X_{t+1}) - \mathbf{v}(X_t) = \hat{\bA}(\pi) \mathbf{v}(X_t) + r(X_t) + \mathbf{\xi}_{t+1} 
\end{equation*} where $\hat{\bA}(\pi)$ is the drift term and $r(X_t)$ is a residual term orthogonal to $H$. Our study of the Galerkin matrix of the discrete derivative here is analogous to that of the Galerkin projection of the Koopman operator, a central object in DMD methods \cite{Williams2015, klus2020}.

\subsection{Regulatory relations and the optimal transport problem} \label{sec:backward-part}

Within the stochastic model described above, our goal is to infer the transport plan $\pi$ and thus the Markov process $X$ governing cell differentiation and evolution. In order to do so, we require the following additional structure: 
\begin{itemize}
\item A measure of \emph{dissimilarity} $d: \cS \times \cS \to [0,\infty)$, i.e.\ a symmetric function with\\ $d(x,y) = 0\;\Rightarrow\; x=y$.
\item A set $\cR$ of \emph{regulatory relations} for the biological system represented by $X$. 
\end{itemize}
The combination of the Markov model $X$ with a set of regulatory relations $\cR$ is the key step of our model. A regulatory relation in $\cR$ is formalized as a triplet $(i,j,r)$ with $r \in \set{\pm 1}$, indicating up/down regulation between the observables $v_i$ and $v_j$. This allows us to encode known regulatory relations between genes, including the splicing dynamics of mRNA transcription. \\

Given the dissimilarity $d$ and the set of regulatory relations $\cR$, our inference method for the transport plan $\pi$ is based on the following principles: 
\begin{itemize}
\item[\textbf{(P1)}] \textbf{Principle of least effort:} from their current state, cells are generally more likely to evolve into a similar state than into a dissimilar state. 
\item[\textbf{(P2)}] \textbf{Validity of regulatory relations:} the governing dynamics of the stochastic cell-fate trajectory $X$ favor consistency with the regulatory relations $\cR$.
\end{itemize}
We formalize the second principle, i.e.\ the consistency of $X$ with the regulatory  relations $\cR$, in the following way. Let $(i,j,r)\in \cR$ and let $\hat{\bA}(\pi)$ be the Galerkin matrix corresponding to the transport plan $\pi$. We say that the transport plan $\pi$ is \emph{consistent} with $(i,j,r)$ if 
\begin{equation} 
r \cdot \big( \hat{\bA}(\pi) \big)_{ji} > 0 
\label{eq:cov}.
\end{equation}
This means that the estimated contribution of $v_i$ at time $t$ to the discrete-time difference of observable $v_j$ from $t$ to $t+1$ must be consistent with the sign of $r$. Due to the time-homogeneous Markov structure of $X$, \eqref{eq:cov} does not depend on $t$. 

\paragraph{Covariance interpretation.} Ultimately, we aim to incorporate the regulatory consistency as penalties into the cost function of an optimal transport problem. The first step is showing that our Galerkin matrix $\hat{\bA}$ permits the following interpretation as a covariance. To this end, define
\[
    \tilde{\bv} = \bG^+\bv.
\]
Note that $\tilde{v}_i$ are not necessarily mean-centered.
\begin{lem} \label{lem:covariance-lemma}
    Let $\cD$ be the set of observables and let $\hat{\bA}(\pi) = \bM(\pi) \bG^+$ be the Galerkin matrix of a stationary Markov process with transport plan $\pi$.
    Then 
    \begin{equation*}
        \big(\hat{\bA}(\pi)\big)_{ji} = \Cov{\tilde{v}_i(X_t)}{v_j(X_{t+1}) - v_j(X_t)} 
    \end{equation*} where the covariance is taken with respect to $(X_t, X_{t+1}) \sim \pi$. 
\end{lem}

\begin{proof}
    Firstly, using the outer product formula and the symmetry of $\bG^+$ we have
    \begin{align*}
        \big(\hat{\bA}(\pi)\big)_{ji} & = \sum_\ell \bM(\pi)_{j \ell} (\bG^+)_{\ell i} =\sum_\ell \bM(\pi)_{j \ell} (\bG^+)_{i \ell} \\
        & =  \sum_\ell (\bG^+)_{i \ell}\big\langle \mathcal{L}_\pi v_j, v_\ell \big\rangle_{L^2(\mu)} = \big\langle \mathcal{L}_\pi v_j, \tilde{v}_i \big\rangle_{L^2(\mu)}.
    \end{align*}
    We then use the tower property of conditional expectation to show that
    \begin{align*}  
    \langle \mathcal{L}_\pi v_j, \tilde{v}_i \rangle_{L^2(\mu)} & = \E{ \tilde{v}_i(X_t) \E{ v_j(X_{t+1}) - v_j(X_t) \mid X_t}}\\
    & =\E{  \E{ \tilde{v}_i(X_t) \big(v_j(X_{t+1}) - v_j(X_t) \big) \mid X_t}}\\
    & =  \E{ \tilde{v}_i(X_t) \big(v_j(X_{t+1}) - v_j(X_t) \big)}.
    \end{align*}
    Finally, the stationarity assumption implies that
    $$\E{v_j(X_{t+1}) - v_j(X_t)} = \int_\cS v_j(y) \mu(dy) - \int_\cS v_j(x) \mu(dx) = 0.$$ It follows that
    $$\E{\tilde{v}_i(X_t) \big(v_j(X_{t+1}) - v_j(X_t)\big)} = \Cov{\tilde{v}_i(X_t)}{v_j(X_{t+1}) - v_j(X_t)}. \qedhere$$
\end{proof}

The upshot is that we have attained a representation of the entries of $\hat{\bA}(\pi)$ as integrals
\begin{equation*} 
r \cdot \big(\hat{\bA}(\pi) \big)_{ji} = \int_{\cS \times \cS} b^{ji}(x,y)\pi(dx,dy)
\end{equation*} over $(\cS \times \cS, \pi)$ using the function 
\begin{equation} \label{eq:kernel-function}
b^{ji}(x,y) := r \tilde{v}_i(x)(v_j(y) - v_j(x)).
\end{equation} Below, this integral representation will allow us to incorporate the interaction terms in the cost function of an optimal transport plan.

\paragraph{Optimal transport formulation.} We can now combine the principles \textbf{(P1)} and \textbf{(P2)} into a variational problem of optimal transport type for the inference of $\pi$. For each $(i,j,r)\in\cR$ we introduce a weight $\alpha_{ij}\geq 0$. We then consider the optimization problem

\begin{equation}\label{eq:RRCOT}
\min_{\pi \in \Pi(\mu,\mu)} \int \Big(d(x,y) - \sum_{(i,j,r) \in \cR} \alpha_{ij} r \, (\tilde{v}_i(x) )(v_j(y) - v_j(x))\Big) \pi(dx,dy).
\end{equation}
The minimization of $d(x,y)$ corresponds to principle \textbf{(P1)}, i.e.\ we aim to minimize the dissimilarity between successive cell states. 
The sum over all regulatory relations penalizes inconsistency with a relation, thus encoding principle \textbf{(P2)}. 
Finally, the fact that we are optimizing over $\Pi(\mu,\mu)$ (and not $\Pi(\mu, \nu)$ for distinct marginals $\nu \neq \mu$) reflects the assumption of homeostasis.
By Lemma \ref{lem:covariance-lemma}, \eqref{eq:RRCOT} is equivalent to
\begin{equation*}
\min_{\pi \in \Pi(\mu,\mu)} \int d(x,y) \pi(dx,dy) - \sum_{(i,j,r) \in \cR} \alpha_{ij} r \, \big(\hat{\bA}(\pi)\big)_{ji}.
\end{equation*}
Note that \eqref{eq:RRCOT} is an unconstrained optimal transport problem of the standard form 
\[\min_{\pi \in \Pi(\mu,\mu)} \int c(x,y) \pi(dx,dy),\]
albeit with an \textit{asymmetric} cost function
\begin{equation}\label{eq:cost_c}
c(x,y) := d(x,y) - \sum_{(i,j,r) \in \cR} \alpha_{ij} r\,(\tilde{v}_i(x) )(v_j(y) - v_j(x)).
\end{equation}
Furthermore, it is well-known (cf.~\cite{peyre2019computational}) that both robustness and computational efficiency of this minimization problem is increased by adding an \text{entropic penalty}, i.e.\ extending it to 
\begin{equation}\label{eq:ERCOT}
\min_{\pi \in \Pi(\mu,\mu)} \int c(x,y) \pi(dx,dy) + \epsilon \mathrm{KL}(\pi\,|\,\mu \otimes \mu),
\end{equation}
where $\mathrm{KL}(\pi\,|\,\mu \otimes \mu)$ is the Kullback--Leibler divergence (or relative entropy) of $\pi$ with respect to the product measure $\mu \otimes \mu$, and $\epsilon > 0$ is the regularization parameter.

\begin{rem} Note that without the regulatory constraints $\cR$, the optimal transport problem \eqref{eq:RRCOT} would have the trivial solution of a transport plan $\pi$ completely concentrated on its diagonal (i.e.\ allowing no state changes at all) for which the transportation cost is zero, due to $d(x,x) = 0$.\footnote{The experiments in Section~\ref{sec:experiments} show that there is some advantage in adding a ``diagonal self-transport penalty'' to mitigate this bias, even when regulatory constraints are present.} 
\end{rem}

\section{Implementation}
\label{sec:workflow-implementation}

Below we explain our implementation of the optimal transport problem constructed in the previous section.
The workflow is implemented as a Python package available at \url{https://github.com/leyijiang17/ghost} and archived on Zenodo~\cite{ghost2026}.

\subsection{Discrete state formulation and truncation}

In practice, the latent state space $\cS$ is unknown and single-cell experimental data only gives access to a sample of $N$ observed cell states. To implement the minimization problem \eqref{eq:ERCOT}, we formulate it on a discrete state space $\cS = \set{x_1, \dotsc, x_N}$ of $N$ states. In this case, the measure $\mu$ can be represented by a vector $\bem$ of positive entries summing to one. We take $\bem_a=1/N$ unless specified otherwise.  The transport plan $\pi$ is then represented by a matrix $\bP\in\Pi(\bem,\bem)$.\footnote{Most of our notation here is chosen to be consistent with \cite{peyre2019computational}.}
The marginal conditions give
\[
    \Pi(\bem,\bem)=\big\{\bP\in\Rplus^{N\times N}\mid
    \bP\bone=\bP^\top\bone=\bem\big\}.
\]

 Functions $f \in L^2(\mathcal{S}, \mu)$ in the standard basis $\{ 1_{x_a} \mid x_a \in \mathcal{S} \}$ are represented as vectors
$$\mathbf{f} = [f(x_1) \, \ldots \, f(x_N)]^\top \in \RR^N.$$ In such a basis, the one-step Koopman operator $\mathcal{K}_\pi$ and discrete-time derivative $\mathcal{L}_\pi$ corresponding to $\pi$ have respective matrix representations
\begin{equation*}
    \bK_\pi  = \big[ \, p(x_b \mid x_a) \, \big]_{ab} = \bW^{-1} \bP \hspace{2em} \text{and} \hspace{2em} \mathbf{L}_\pi = \mathbf{K}_\pi - \bI = \bW^{-1} \bP  -\bI,
\end{equation*} where $\bW = \text{diag}(\mathbf{m})$. We assemble the evaluated observables and their derivatives into matrices by defining $$\bV :=
\begin{bmatrix} \label{eq:matrix-K-L}
v_1(x_1) & \cdots & v_1(x_N)\\
\vdots & \ddots & \vdots\\
v_n(x_1) & \cdots & v_n(x_N)
\end{bmatrix}  \hspace{2em} \text{and} \hspace{2em} \dot{\bV}(\pi) := 
\begin{bmatrix} 
(\mathcal{L}_\pi v_1)(x_1) & \cdots & (\mathcal{L}_\pi v_1)(x_N)\\
\vdots & \ddots & \vdots\\
(\mathcal{L}_\pi v_n)(x_1) & \cdots & (\mathcal{L}_\pi v_n)(x_N)
\end{bmatrix} = \bV \bL_\pi^\top.$$

In the numerical implementation, we center the observables against the mass-weighted mean using the map
\[
    v_i\mapsto v_i-\sum_a \bem_a v_i(x_a).
\]
We then compute the Gram matrix $\bG=\bV\bW\bV^\top$ using the centered data matrix. This is the mass-weighted covariance matrix.

\paragraph{Stability and truncation.} The stability of the Galerkin matrix $\hat{\bA}(\pi)$ can be analyzed via the Gram matrix $\bG$. Using symmetry, the Gram matrix and its pseudoinverse decompose as
\begin{equation*}
    \bG = \sum_{\ell = 1}^{n'} \lambda_\ell u_\ell u_\ell^\top \hspace{2em} \text{and} \hspace{2em} \bG^+ = \sum_{\ell = 1}^{n'} \lambda_\ell^{-1} u_\ell u_\ell^\top
\end{equation*} where $n' \leq n$ is the number of non-zero eigenvalues and $\lambda_1 \geq \ldots \geq \lambda_{n'}$. We make the assumption that small eigenvalues correspond to noise rather than biological signal. Under this assumption, the problem of using the pseudoinverse is that eigenvalues $\lambda_\ell$ that are close to zero are inverted thus amplifying the noise. 

To mitigate this effect, we restrict our study of the discrete derivative to the subspace $$H_k := \text{span}\{ u_\ell^\top \bv \mid 1 \leq \ell \leq k \}$$ spanned by the functions corresponding to the first $k$ eigenvectors of $\bG$. We define the projected set of observables $\mathcal{D}_k = \{ v_i^{(k)} := P_{H_k} v_i \mid 1 \leq i \leq n \}$, which we write in vector notation as
$$\bv^{(k)} = \begin{bmatrix} P_{H_k} v_1 & \ldots & P_{H_k} v_n \end{bmatrix}^\top =\bQ_k\bv \hspace{2em} \text{for} \hspace{2em} \bQ_k := \sum_{\ell = 1}^{k} u_\ell u_\ell^\top.$$
The truncated observable $v_i^{(k)}$ represents the original observable minus its projection onto the orthogonal complement of $H_k$, which we assume contains mostly noise. Thus, the regulatory relations between $v_i^{(k)}$ and $v_j^{(k)}$ only account for information about the two observables contained in $H_k$ by design.

The results of Section~\ref{sec:forward-part} apply directly to the projected dictionary $\mathcal{D}_k$. In particular, the projected observables and their derivatives have evaluation matrices
\[
    \bV_k = \bQ_k\bV \qquad\text{and}\qquad \dot{\bV}_k(\pi) = \bV_k\bL_\pi^\top.
\]
The corresponding moment and Gram matrices are
\begin{equation} \label{eq:truncated-galerkin-matrices}
    \bM_k(\pi) = \dot{\bV}_k(\pi)\bW\bV_k^\top, \qquad \bG_k = \bV_k\bW\bV_k^\top,
\end{equation}
which, by Equation~\eqref{eq:galerkin-matrices}, give the truncated Galerkin matrix
\begin{equation} \label{eq:directed-covariance-decomposition}
    \hat{\bA}_k(\pi) = \bM_k(\pi)\bG_k^+.
\end{equation}

\subsection{Discrete optimal transport}
\label{sec:discrete-optimal-transport}

Applying Equation~\eqref{eq:kernel-function} to the projected dictionary $\cD_k$, we obtain the regulatory matrices
\begin{equation}
    \label{eq:discreteOT-kernel}
    \bB^{ji,r}_{ab}
    = r(\tilde{\bV}_k)_{ia}\big((\bV_k)_{jb}-(\bV_k)_{ja}\big),
    \qquad \tilde{\bV}_k = \bG_k^+\bV_k.
\end{equation}
By Lemma~\ref{lem:covariance-lemma}, these satisfy
$\langle\bB^{ji,r},\bP\rangle_F=r(\hat{\bA}_k(\pi))_{ji}$ for each $(i,j,r)\in\cR$.
With $\bD_{ab}=d(x_a,x_b)$, the discrete cost in Equation~\eqref{eq:cost_c} is
\[
    \bC_k = \bD-\sum_{(i,j,r)\in\cR}\alpha_{ij}\bB^{ji,r}.
\]

In the numerical experiments, we choose the squared Euclidean distance,\footnote{The squared Euclidean distance is the canonical cost of optimal transport, underlying the quadratic (Wasserstein-2) problem, and it is the standard dissimilarity used for optimal-transport-based inference of single-cell trajectories \cite{schiebinger19, tronstad2025multiot}.} 
$$\bD_{ab}=\lVert\bv^{(k)}(x_b)-\bv^{(k)}(x_a)\rVert_2^2,$$
as the dissimilarity metric between the projected observables.

We use a common regulatory weight $\alpha$ and set $\bB=\sum_{(i,j,r)\in\cR}\bB^{ji,r}$.
To match magnitudes, we rescale $\bB$ with $s=\sd\{\bD_{ab}\}/\sd\{\bB_{ab}\}$, the standard deviations taken over the off-diagonal entries $a \neq b$.
With a diagonal self-transport penalty $\rho\geq0$, the resulting cost matrix is
\begin{equation}
    \label{eq:cost_matrix}
    \bC_{ab}=\bD_{ab}-\alpha s \bB_{ab}\quad\text{for  } a\neq b, \qquad \bC_{aa}=\rho.
\end{equation}
For fixed marginals, the discrete formulation of Equation~\eqref{eq:ERCOT} is
\begin{equation}
    \label{eq:discrete_OT_primal}
    \bP^* = \argmin_{\bP\in\Pi(\bem,\bem)}
    \big(\langle\bC,\bP\rangle_F-\epsilon\bH(\bP)\big),
\end{equation}
where $\bH(\bP)=-\sum_{a,b}\bP_{ab}(\log\bP_{ab}-1)$ with the convention $0\log 0=0$.
We compute the optimal transport plan using log-domain Sinkhorn iterations~\cite{Cuturi2013}.

Column $a$ of $\dot{\bV}_k(\pi^*)$ gives the expected one-step displacement of cell $a$ in the projected observables.
The corresponding interaction terms are obtained via Equation~\eqref{eq:directed-covariance-decomposition}.
Since regulatory relations enter the cost as soft constraints, we can check \emph{a posteriori} whether $r\cdot (\hat{\bA}_k(\pi^*))_{ji}>0$ for each $(i,j,r)\in\cR$.

\paragraph{Nirvana state.} To model birth and death we add the nirvana state $x^\dagger=x_0$ to the $N$ observed cells and work with the mass vector $\bar\bem=(m_\dagger,(1-m_\dagger)\bem)$, where the nirvana mass $m_\dagger\in[0,1)$ is the stationary fraction of mass in nirvana, a hyper-parameter. On top of the cost $\bC$ on the cells, we set $\bar\bC_{0a}=\bar\bC_{a0}=c_\dagger$ for birth and death, and $\bar\bC_{00}=c_{\dagger\dagger}$.  Then, a transport plan with nirvana state $\bar\bP\in\Pi(\bar\bem,\bar\bem)$ has birth mass $\bar\bP_{0a}$ and death mass $\bar\bP_{a0}$. We call $\beta_a=\bar\bP_{0a}/\bar m_a$ and $\delta_a=\bar\bP_{a0}/\bar m_a$ the birth and death probability of cell $a$.

\subsection{Dual problem and Hodge decomposition}

The cost function $\bC_k$ depends on a choice of the weights $\alpha_{ij}$ of the regulatory relations. If no a priori knowledge on different strengths of the relations is available, it is natural to set all weights equal to $\alpha_{ij} = \alpha$ for some $\alpha>0$. For such an $\alpha$, let $\bP_\alpha$ and $T(\alpha)$ denote the optimal plan and value of~\eqref{eq:discrete_OT_primal}.
Introducing potentials $\bef,\bg$ for the two marginals gives the Lagrangian and dual problem~\cite[Props.~4.3 and~4.4]{peyre2019computational}
\begin{align}
    \cL(\bP,\bef,\bg) &= \langle\bC,\bP\rangle_F - \epsilon\bH(\bP)
    + \langle\bef,\bem-\bP\bone\rangle + \langle\bg,\bem-\bP^\top\bone\rangle, \label{eq:lagrangian}\\
    T(\alpha) &= \max_{\bef,\bg\in\RR^N}
    \left\{\langle\bef+\bg,\bem\rangle
    -\epsilon\sum_{a,b}\exp\left(\frac{\bef_a+\bg_b-\bC_{ab}}{\epsilon}\right)\right\}. \label{eq:optimize_alpha_ij}
\end{align}
For $\epsilon>0$ and strictly positive $\bem$, the optimal potentials $\bef$ and $\bg$ are unique (up to opposite constant shifts).

\begin{rem} In some cases, the dual problem can be used to select the $\alpha$ parameter. Let $R(\bP)=\langle\bB,\bP\rangle_F$ be the regulatory component of the cost.
By~\cite[Prop.~9.2]{peyre2019computational}, $T$ is concave and differentiable with $T'(\alpha)=-sR(\bP_\alpha)$. Thus $R(\bP_\alpha)$ is nondecreasing in $\alpha$ for fixed $s>0$.
If some feasible plan has positive score, evaluating the objective at that plan shows that $T(\alpha)\to-\infty$ as $\alpha\to\infty$.
Hence the threshold $$\alpha_*=\inf\{\alpha\geq 0\mid R(\bP_\alpha)>0\}$$ maximizes $T$ over $[0,\infty)$ (note, however, that $\alpha^*$ may be zero). A positive aggregate score does not guarantee agreement with every regulatory sign.
\end{rem}

In the following we describe how we can use the optimal transport plan and the Lagrange dual variables $\bef$, $\bg$ to separate cycling from branching dynamics.
Let $\bP^*$ be the optimal transport plan solving \eqref{eq:discrete_OT_primal}. We set $\bK = \bW^{-1}\bP^*$ to be the normalization by the mass.
Consider the complete graph $K_{N}$ on $N$ vertices. 
We define the \emph{log-odds edge flow} $\bL_{ab} := \log \bK_{ab} - \log \bK_{ba}$. This means that $\bL$ is an alternating function on the set of oriented edges of $K_{N}$, represented by a skew-symmetric matrix. By the Helmholtz--Hodge decomposition, see for instance \cite{lim2020hodge}, the set of all edge flows $\cE = \{\bE \in \RR^{N\times N} \mid \bE_{ab} = -\bE_{ba}\}$  can be decomposed as
\begin{equation}
    \label{eq:hodge_decomposition}
    \cE = \ker(\div) \oplus \im(\nabla).
\end{equation}
Here, $\div$ is the operator that associates to each edge flow $\bX$ a function on the set of vertices via
$$
    (\div~\bX)_a = \sum_{b=1}^N \bX_{ab},
$$
and $\nabla$ is the discrete gradient that takes a function $\bh$ on the vertices of $K_{N}$ to an edge flow via $(\nabla \bh)_{ab} = \bh_a - \bh_b$. 
In particular, the log-odds flow $\bL$ decomposes uniquely into $\bL = \nabla \bphi + \bZ$ with $\div~\bZ = 0$. We give an explicit decomposition of $\bL$ below in terms of the dual variables $\bef$ and $\bg$ of the Lagrangian \eqref{eq:lagrangian}. Let us define
$$
    \bpsi := -\log \bem + \frac{1}{\epsilon}(\bef - \bg),
$$
where $\bef$ and $\bg$ are as in \eqref{eq:lagrangian} and the logarithm is applied coordinatewise. Moreover, we define the edge flow $\bXi$ as the asymmetric part of the cost function, $\bXi := \bC^\top - \bC$.
We denote by $\Delta_0$ the graph Laplacian $\Delta_0 = -\div\circ \nabla$ and by $\Delta_0^{+}$ its Moore--Penrose pseudoinverse.

\begin{prop}
    \label{prop:explicit_hodge_decomposition}
    The log-odds edge flow $\bL$, as defined by an optimal transport plan $\bP^*$ solving \eqref{eq:discrete_OT_primal}, can be decomposed into gradient and divergence-free part as
    $$
        \bL = \nabla \bphi + \bZ \quad \text{with} \quad \bphi = \bpsi - \frac{1}{\epsilon} \Delta_0^+ \div~\bXi, \quad \bZ = \frac{1}{\epsilon} ( \Id + \nabla \Delta_0^+ \div)\bXi.
    $$
\end{prop}

\begin{rem}
    We observe that if all regulatory matrices $\bB^{ji,r}$ are symmetric (so in particular the cost matrix $\bC$ is symmetric), then $\bXi = 0$ and hence the log-odds edge flow is a pure gradient. The asymmetric cost $\bXi$ itself is not yet divergence-free, so we need to modify it by $\nabla\Delta_0^+\div$.
\end{rem}

\begin{proof}[Proof of Proposition \ref{prop:explicit_hodge_decomposition}]
    The optimal transport plan $\bP^*$ can be rewritten in terms of the Gibbs kernel \cite[Prop.\ 4.3]{peyre2019computational} as
    \[
        \bP^*_{ab} = \exp\left( \frac{1}{\epsilon} \left(\bef_a + \bg_b - \bC_{ab} \right) \right).
    \]
    Plugging in the definitions of $\bK, \bL$ and $\bpsi$, it follows that 
    \[\bL_{ab} = \bpsi_{a} - \bpsi_b + \frac{1}{\epsilon} \bXi_{ab}.\]
    It remains to show that $\bZ$ is divergence-free. Indeed, note that $\div\circ\nabla = -\Delta_0$ and that $\Delta_0$ is invertible on the image of $\div$. Therefore, $\div(\bZ) = \tfrac{1}{\epsilon}(\div - \Delta_0\Delta_0^+\div)\bXi = 0$, as required.
\end{proof}

We use the gradient part $\bphi$ in Section \ref{sec:synthetic} to differentiate cycling from branching behavior in a synthetic example simulating a Waddington branching landscape.

\begin{rem}
    \label{rem:Vietoris-Rips}
    If the graph $K_{N}$ is upgraded to a two-dimensional simplicial complex, the decomposition \eqref{eq:hodge_decomposition} can be made more refined by further decomposing $\ker(\div)$ into $\im(\mathrm{curl}^*) \oplus \ker(\Delta_1)$, where $\Delta_1$ is the Helmholtzian of the simplicial complex; see \cite{lim2020hodge} for details. The space $\ker(\Delta_1)$ consists of harmonic edge flows and has dimension equal to the first Betti number $\beta_1$ of the simplicial complex. A basis is given by a set of independent cycles. \par
    One could obtain a filtered simplicial complex by constructing a Vietoris--Rips complex on the vertices using, for example, a dissimilarity $d$ informed by the transport plan $d_{ij} = 1 - \max \{\bK_{ij}, \bK_{ji}\}$ if $i\neq j$ and $d_{ii}=0$. This can be used as an input to a further topological data analysis; in particular, an independent cycle basis for the log-odds edge flow can be obtained. We do not pursue this direction any further in this document and leave it for future work. 
\end{rem}

\section{Numerical experiments}
\label{sec:experiments}

In this section, we demonstrate the framework in both synthetic examples (a circle, a lima\c{c}on, an annulus (closed systems) and a semi-annulus (open system)), a simulated Waddington branching landscape and a biological example, the cell cycle. The code for reproduction is available at \url{https://github.com/leyijiang17/ghost-paper} (Zenodo~\cite{ghostpaper2026}).

\subsection{Synthetic examples} \label{sec:synthetic}

\paragraph{Closed systems.}
\begin{figure}
    \centering
    \includegraphics[width=1\linewidth]{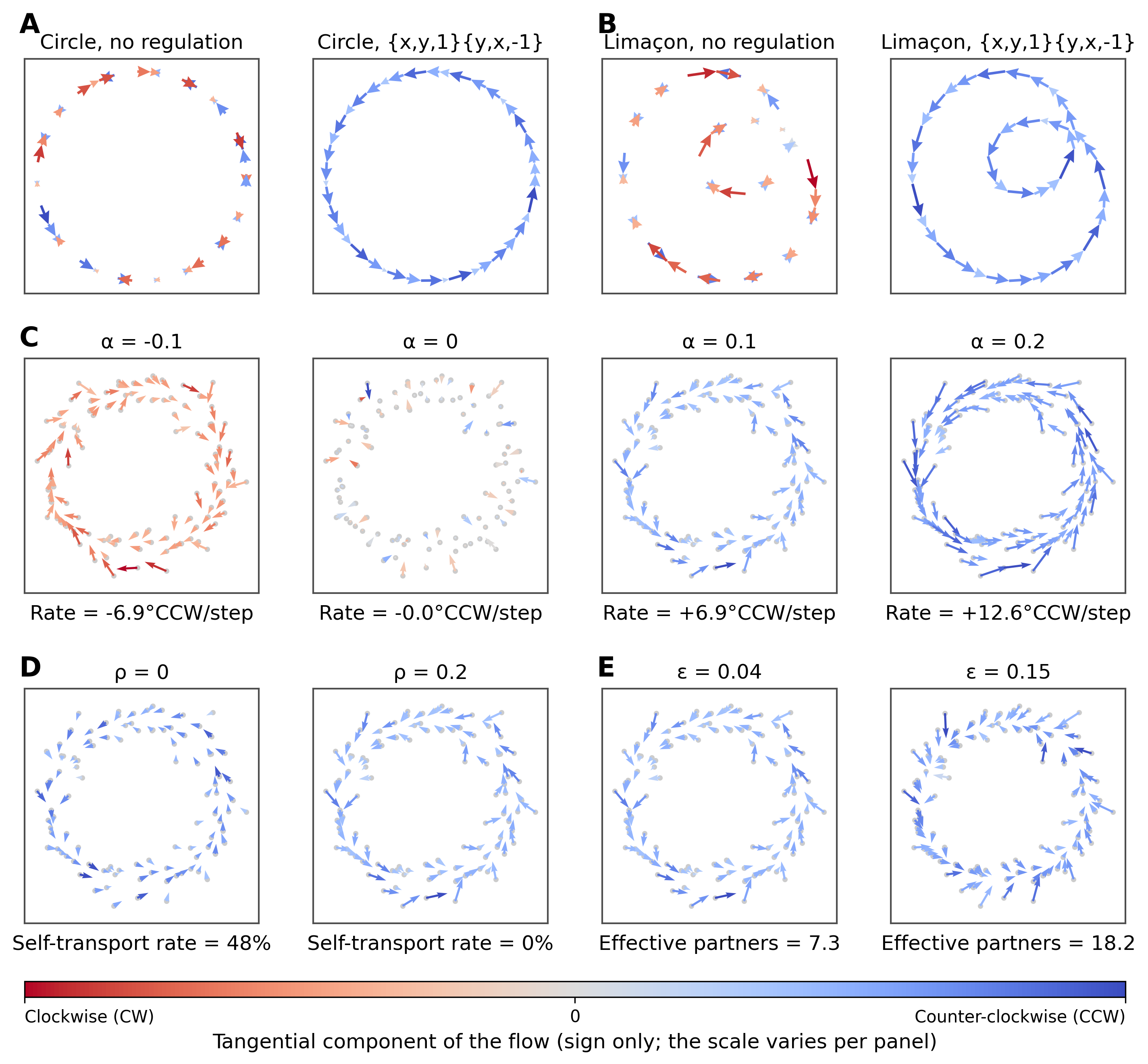}
    \caption{\textbf{Regulatory constraints induce consistent circulation in synthetic examples.} 
    $N$ points in $\mathbb{R}^2$ are sampled with uniform measure $m$ and coordinate observables $v_x, v_y$ from a circle (A, $N=42$), a lima\c{c}on (B, $N=42$), and a thickened noisy circle (C-E, $N=100$). Arrows at each point $x_a$ indicate the most probable displacement 
    (A, B) or barycentric displacement (C-E) under the optimal transport plan $\bP$, colored by signed tangential displacement (blue: counter-clockwise, CCW; red: clockwise, CW).
    (A, B, left) Unconstrained plans ($\cR=\emptyset$). (A, B, right) Constrained plans with $\cR=\{(v_x,v_y,+1),(v_y,v_x,-1)\}$ induce consistent CCW circulation.
    (C) Mean signed angular displacement ($^\circ$CCW/step) versus regulatory weight $\alpha$ ($\epsilon=0.04$, $\rho=0.2$). 
    (D) Self-transport rate (fraction of points remaining at $x_a$) versus diagonal penalty $\rho$ ($\alpha=0.1$, $\epsilon=0.04$).
    (E) Average effective number of transport partners (see Eq.~\eqref{eq:perplexity}) versus entropic weight $\epsilon$ ($\alpha=0.1$, $\rho=0.2$). }
    \label{fig:circle}
\end{figure}

We first consider state spaces $\cS$ embedded in $\RR^2$, with samples from a circle or a lima\c{c}on. The observable dictionary $\cD = \{v_x,v_y\}$ consists of the $x$- and $y$-coordinate functions. No further truncation is necessary.
Figures~\ref{fig:circle} A, B illustrate the effects of regulatory constraints 
\[\cR=\{(v_x,v_y,+1), (v_y,v_x,-1)\}.\]
The unconstrained transport has no preferred orientation, while $\cR$ selects a single, spatially uniform circular flow. The regulatory term in the cost \eqref{eq:cost_c} fixes a global orientation of the dynamics, independent of the particular geometry of $\cS$.

Figures~\ref{fig:circle} C--E vary the three hyper-parameters that govern this behavior. The weight $\alpha$ trades off dissimilarity minimization \textbf{(P1)} against regulatory consistency \textbf{(P2)}: its sign sets the direction of the induced dynamics and its magnitude the strength, with $\alpha=0$ recovering plain optimal transport. The diagonal penalty $\rho$, added to the cost \eqref{eq:cost_matrix} as $\rho \cdot \Id_n$, counteracts the generic bias of optimal transport toward the zero-cost diagonal solution, which can persist even under active regulatory constraints. Finally, $\epsilon$ governs the entropic trade-off between a sparse, near-deterministic plan and a smoother, more diffuse one, independently of $\cR$.
In Figure~\ref{fig:circle} E, we quantify this spread using the row-wise Shannon entropy of the normalised transport plan $\bK$, $\bH_a = -\sum_{b=1}^{N} \bK_{ab} \log \bK_{ab}$, and the corresponding mean perplexity, i.e.\ the average effective number of transport partners,
\begin{equation}
\label{eq:perplexity}
\operatorname{Perp}(\bK) = \frac{1}{N} \sum_{a=1}^{N} \exp(\bH_a) \in [1, N].
\end{equation}
The mean perplexity equals $1$ when each point maps deterministically to a single target and can go up to $N$ for a uniform distribution across all $N$ points.

\begin{figure}
    \centering
    \includegraphics[width=1\linewidth]{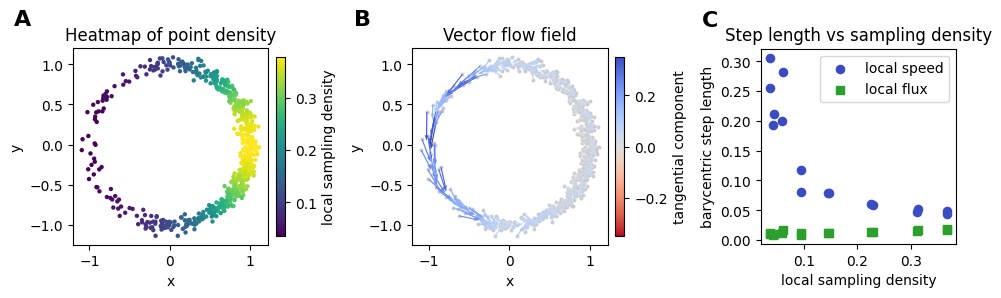}
    \caption{\textbf{Recovering local cycle speed from non-uniform sampling density.} $N=600$ points sampled on a circle with varying density and uniform cell mass $m=1/N$. 
    (A) Sampled points colored by analytic local density at true phase $\theta$. 
    (B) Inferred barycentric displacement field, colored by tangential displacement; displacements are shorter in dense regions and longer in sparse regions. 
    (C) Local speed (circles) decreases sharply with density, while flux ($\text{speed} \times \text{density}$, squares) remains approximately constant.}
    \label{fig:density}
\end{figure}

In homeostasis, the stationary density $\mu$ carries intrinsic kinetic information. All transport plans in $\Pi(\mu,\mu)$ imply local mass conservation, i.e.\ the net probability current $\bJ=\bP-\bP^{\top}$ has zero divergence, since $\div~\bJ = (\bP - \bP^\top)\bone = 0$. Assume that the cell population is located around a circle. Then for each small segment $\Delta s$ of the circle, the flux $F$, i.e.\ the net probability mass passing through $\Delta s$, is constant. Heuristically, we have $F \approx \frac{\Delta m}{\Delta s} \omega$, where $\Delta m$ is the mass of $\Delta s$ and $\omega$ is the average tangential velocity on the segment $\Delta s$. In other words, the velocity is approximately inversely proportional to the sampling density. Biologically, states that cells pass through quickly are sampled less often than states where they linger. Figure~\ref{fig:density} demonstrates that GHOST empirically recovers this kinetic relationship on a non-uniformly sampled circle, where the velocity is estimated by the  projection to the tangent space of the barycentric displacement $b(x)$ calculated from the transport plan via 
\[
    b(x_a) = (\cL_\pi \bv)(x_a) = \frac{1}{\bem_a} \sum_{b} \bP_{ab} (\bv(x_b) - \bv(x_a)).
\]
Indeed, in Figure~\ref{fig:density} we observe that the tangential component of the barycentric displacement is approximately inversely proportional to the local density (A and B), while the local flux stays approximately constant (C).

\paragraph{Open system.}
\begin{figure}
    \centering
    \includegraphics[width=\linewidth]{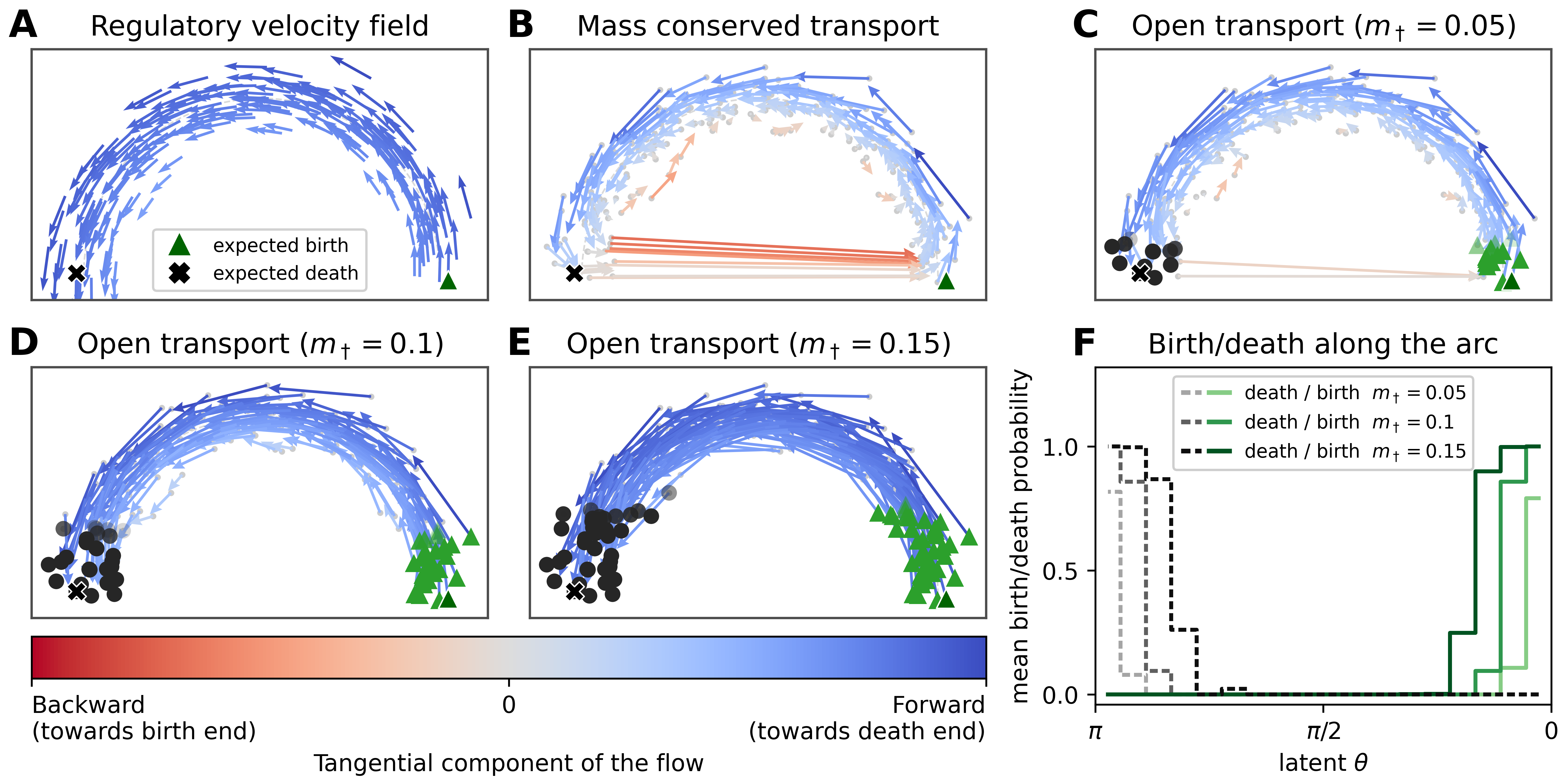}
    \caption{\textbf{Recovering sources and sinks on an open trajectory.} $N=220$ points sampled on an open semi-annulus. In A-E, arrows show barycentric displacement, colored by signed tangential component (blue: forward, $\theta \to \pi$; red: backward, $\theta \to 0$).
    (A) Ground-truth regulatory field $f_a$ with designated birth ($\theta=0$) and death ($\theta=\pi$) boundaries. 
    (B) Closed/mass-conserving transport plan. 
    (C-E) Open transport plans with nirvana state for $m_\dagger \in \{0.05, 0.1, 0.15\}$; diamonds and circle markers denote inferred birth ($\beta_a$) and death ($\delta_a$) probabilities, respectively, with opacity proportional to probability.
    (F) Spatial profile of mean inferred birth and death probabilities along latent coordinate $\theta$ for each mass $m_\dagger$. }
    \label{fig:semiannulus}
\end{figure}

The annulus example models a closed system where $\Pi(\bem,\bem)$ enforces local mass conservation, limiting dynamics to circulatory flows. Real cellular processes violate this conservation through birth, death, and terminal differentiation. Enforcing balanced marginals $P\mathbf 1=P^\top\mathbf 1=\bem$ on open dynamics introduces structural artifacts: on an open arc with a birth end ($\theta=0$) and death end ($\theta=\pi$), the ground-truth regulatory velocity field advects cells from birth to death unidirectionally  (Figure~\ref{fig:semiannulus} A), but balanced transport leads to a small number of long, unphysical backward transitions from death to birth (Figure~\ref{fig:semiannulus} B). Adding to the state space a nirvana state $x^\dagger$ with nirvana mass parameter $m_\dagger$ rectifies the flow by attributing birth probabilities $\beta_a=\tilde P_{0 a}$ near $\theta=0$ and death probabilities $\delta_a=\tilde P_{a 0}$ near $\theta=\pi$ (Figures~\ref{fig:semiannulus} C--E). As $m_\dagger$ increases, the exchanged increases while birth and death stay in the same places (Figure~\ref{fig:semiannulus} F), so GHOST can reconstruct non-conservative developmental trajectories.

\paragraph{Pair of pants.}
We illustrate how our method detects both circular as well as branching trajectories on a snapshot of cells sampled from a simulated homeostatic Waddington landscape \cite{waddington57} shaped like a ''pair of pants'', inspired by \cite{rand21,saez22}. The branching inference is based on the Hodge decomposition in Proposition \ref{prop:explicit_hodge_decomposition}, enabling us to detect and distinguish the two ``legs'' of the pants while also inferring a circular movement around the ``waistline''.

\begin{figure}
    \centering
    \includegraphics[width=1\linewidth]{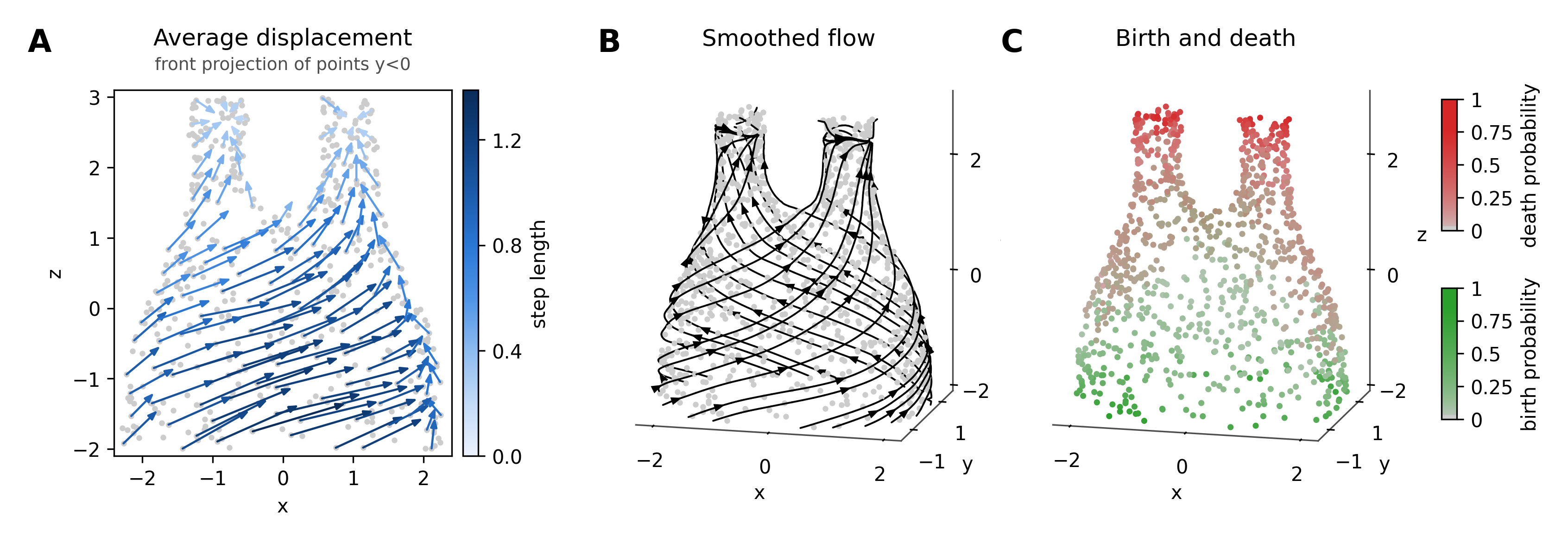}
    \caption{\textbf{Optimal transport on the pair of pants.} $N=1000$ points sampled on the Cassini pair of pants. The transport plan is obtained from the regulatory relations $\cR=\{(v_x,v_y,+1),(v_y,v_x,-1)\}$, with an added term $z_b - z_a$ in the cost function leading to an upward drift. 
    (A) Average displacement with the mean step length. 
    (B) Smoothed flow field.  
    (C) Transition rates from (birth) and to (death) the nirvana state.}
    \label{fig:pair_of_pants_1}
\end{figure}

The valley floor of the landscape is a Cassini surface; a point $(x,y,z)$ lies on the surface if it satisfies an algebraic equation of the form
\[
    ((x-a)^2 + y^2)((x+a)^2 + y^2) = b(z)^4.
\]
The vertical coordinate $z$ acts as a upward maturation drift. The snapshot contains $N=1000$ cells drawn on the surface at random, as displayed in Figure \ref{fig:pair_of_pants_1}. The cells enter the surface at $z=-2$, circulate anti-clockwise around the $xy$-cross-section and later branching into the two upper legs, leaving the surface at $z=3$. A nirvana state $x^\dagger$ is used with fixed mass making up $10\%$ of the total mass, and fixed birth/death cost equal to the diagonal penalty $\rho$ which is taken to be the median squared distance. As a regulatory relation we again include $\cR=\{(v_x,v_y,+1),(v_y,v_x,-1)\}$, leading to a circular motion around the surface. In addition to that, we include the terms $z_b - z_a$ into the asymmetric cost term $\bB_{ab}$ for all $a,b$ such that $x_a\neq x^\dagger \neq x_b$. This leads to an incentivization of cell births at the bottom and cell deaths at the top. The regulatory terms enter the effective cost $\bC=\bD-\alpha\bB$ with weight $\alpha=0.5$, the entropic regularization strength is $\epsilon = 0.05\rho$. The resulting average flow and smoothed flow is depicted in Figure \ref{fig:pair_of_pants_1}A, B. One observes a circular motion that spirals upwards anti-clockwise towards the legs.

The birth and death rates are shown in Figure \ref{fig:pair_of_pants_1}C. Transition from nirvana is exclusive to the cells at the lower circle, while transition to nirvana only happens along the differentiated legs. 

\begin{figure}
    \centering
    \includegraphics[width=1\linewidth]{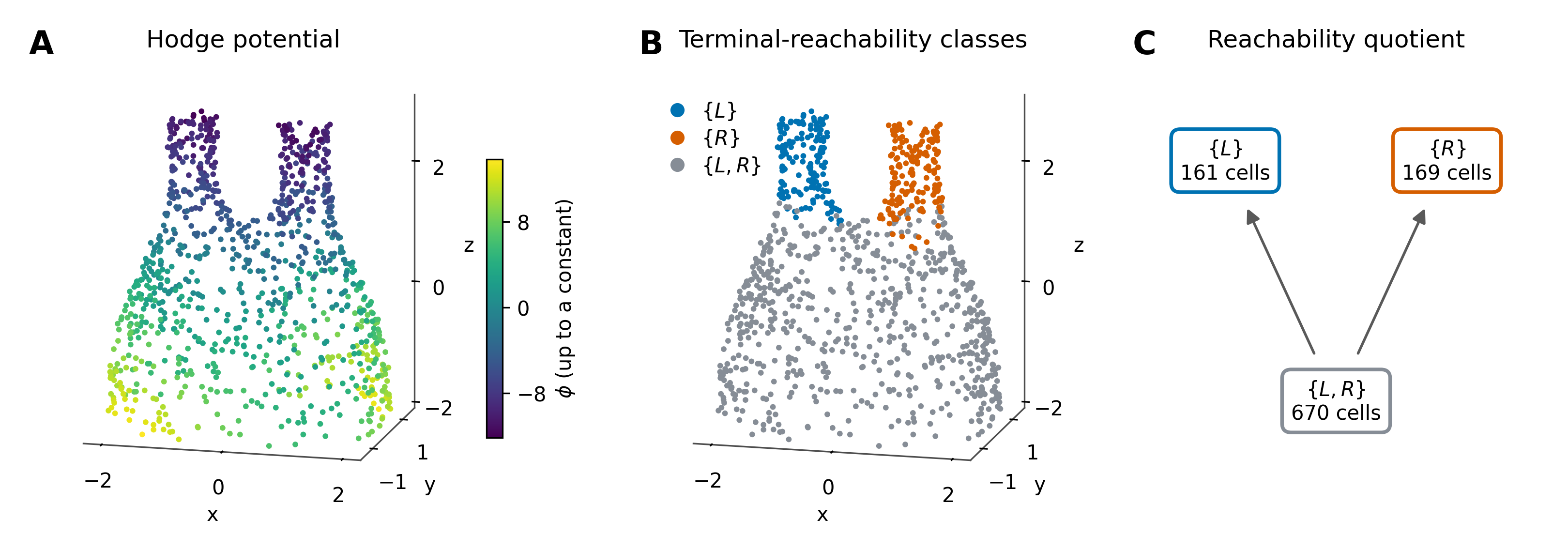}
    \caption{\textbf{Hodge potential and inferred cell differentiation DAG.} 
    (A) The mean-centered Hodge potential $\bphi$ obtained from the dual transport variables of the transport plan in Fig.~\ref{fig:pair_of_pants_1}. 
    Using $\bphi$, we obtain a sparse graph $\Gamma$ where only the most likely transitions of the transport plan survive as directed edges. Its condensation DAG $H_\Gamma$ has two sinks, the terminal states corresponding to the two upper legs. 
   (B) Cells colored by their terminal-reachability classes in $H_\Gamma$. 
   (C) Cell differentiation graph $\Delta$, as the quotient of $H_\Gamma$ modulo reachability.}
    \label{fig:pair_of_pants_2}
\end{figure}

From the dual potentials $\bef$ and $\bg$ obtained via Sinkhorn's algorithm, we can compute the gradient part $\bphi$ of the log-odds edge flow as in Proposition \ref{prop:explicit_hodge_decomposition}. The function $\bphi$ is viewed as a scalar function on the vertices of the complete graph, with nodes corresponding to the cells (excluding $x^\dagger$). It is depicted in Figure \ref{fig:pair_of_pants_2}A. We then turn the complete graph into a sparser and directed graph $\Gamma$ as follows. 
Let $\bP$ denote the optimal transport plan. For each cell $x_a$ we consider a transport $k$-nearest neighborhood
\[
    \cN_a(k) = \big\{x_b\in\cS\setminus\{x^\dagger, x_a\} \mid \tfrac{1}{2}(\bP_{ab} + \bP_{ba}) \text{ is among the } k \text{ largest such values}\big\}.
\]
The vertex set is then defined as the union of all such neighborhoods, for an appropriate choice of $k$ (in our case $k=65$): $V(\Gamma) = \bigcup_{1\leq a\leq N} \cN_a(65)$.
We add in directed edges as follows. Let $\delta = \delta_{\rm rel} (\max_{a>0} \bphi_a - \min_{a>0} \bphi_a)$ with $\delta_{\rm rel} = 0.5\%$ the potential tolerance. Then the edges are
\[
    E(\Gamma) = \left\{ (a,b) \in V(\Gamma)\times V(\Gamma) \mid x_b\in\cN_a(k)~\text{and}~\bphi_b \leq \bphi_a + \delta \right\}.
\]
This means that a directed edge follows the gradient flow since $\bphi$ is (almost) decreasing along an edge, with a slight tolerance where both directions are allowed whenever $|\bphi_a - \bphi_b| \leq \delta$ to accommodate for imperfections in the transport plan. 

To infer the cell differentiation, we compute the strongly connected components (SCCs) of $\Gamma$, i.e.\ subsets $C$ of $V(\Gamma)$ such that there is a directed path in $\Gamma$ between any two vertices of $C$. SCCs can be computed efficiently using Tarjan's algorithm in $\cO(|V(\Gamma)| + |E(\Gamma)|)$ time. 
We then form the \emph{condensation directed acyclic graph (DAG)} $H_\Gamma$ of $\Gamma$. Vertices of $H_\Gamma$ are the SCCs of $\Gamma$, with a directed edge from $C_1$ to $C_2$ if there exist vertices $u\in C_1\subset V(\Gamma),~ v\in C_2\subset V(\Gamma)$ and a directed edge $(u,v)\in E(\Gamma)$.
We call the sinks of $H_\Gamma$ the \emph{terminal states}. They correspond to fully differentiated cell types. Taking the quotient graph of $H_\Gamma$ by the reachability relation and removing self-loops leaves us with a DAG $\Delta$, the \emph{cell differentiation DAG}. Vertices of $\Delta$ correspond to terminal reachability classes, i.e.\ cell potencies; the edges represent a differentiation event.

In the pair of pants example, the terminal states correspond to cells ending up in one of the legs (Figure \ref{fig:pair_of_pants_2}B). There are three terminal reachability classes, two corresponding to the left resp.\ right leg, and one omnipotent ``stem cell'' class with the potential to reach either of the two legs.
The cell differentiation DAG $\Delta$ is shown in Figure \ref{fig:pair_of_pants_2} C. It is a quotient of the condensation DAG $H_\Gamma$ which consists of $268$ vertices corresponding to SCCs of $\Gamma$.

The construction of $\Delta$ involved two noncanonical hyper-parameter choices: the size $k$ of the transport neighborhoods used in the sparsification $\Gamma$; and the potential tolerance $\delta_{\rm rel}$ allowing for little flow in the ``wrong'' direction. Our numerical results suggest that while both $\Gamma$ and the condensation DAG $H_\Gamma$ vary greatly for different parameter choices, the cell differentiation graph $\Delta$ is stable in a wide parameter range. 
We observe that for $40 \leq k \leq 110$ and $0 \leq \delta_{\rm rel} \leq 0.01$, there are two terminal states that can be correctly identified as the two upper legs. 
\subsection{Biological example} \label{sec:cell-cycle}
\paragraph{From single-cell data to $\bV$.} For a single-cell RNA sequencing (scRNA-seq) data set, cells are the points $x_1,\dots,x_N$, and the observables are the measured genes $v_1,\dots,v_n$. The matrix $\bV$ is the (normalized) gene expression matrix, with $\bV_{i,a}$ the expression of gene $i$ in cell $a$. 

\paragraph{Regulation from RNA velocity.} When measurements resolve, for a panel of genes, both unspliced and spliced transcript counts, each gene $g$ contributes a pair of observables $v_u^{(g)},v_s^{(g)}$ to~$\bV$. 
Elementary RNA-velocity kinetics for a single gene, 
$$
\dot u = -\beta u,
\qquad
\dot s = \beta u-\gamma s,
$$
read unspliced count $u$ driving spliced production at rate $\beta$, with both species decaying (splicing removes $u$; degradation removes $s$). The sign pattern of this right-hand side is taken directly as a regulatory prior: unspliced upregulates spliced, $(v_u^{(g)},v_s^{(g)},+1)\in\mathcal R$, and each species self-decays, $(v_u^{(g)},v_u^{(g)},-1),(v_s^{(g)},v_s^{(g)},-1)\in\mathcal R$ for all genes $g$ in the panel.

\begin{figure}
    \centering
    \includegraphics[width=1\linewidth]{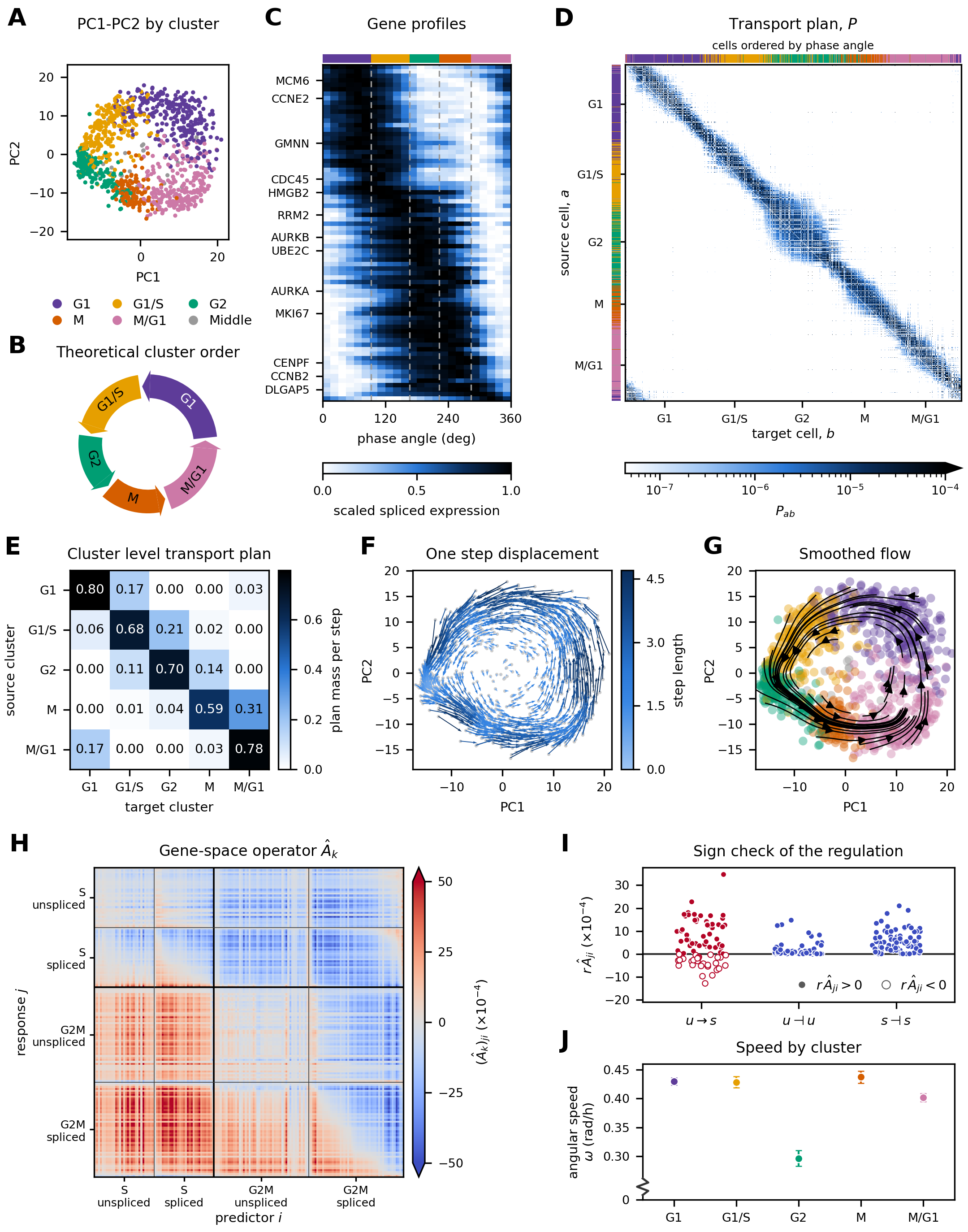}
    \caption{\textbf{GHOST recovers the direction of the cell cycle of dermal fibroblasts.}
    (A) Proliferative cells ($N=1137$) in the first two principal components of 80 cell-cycle genes (spliced and unspliced counts, $n=160$), coloured by the clusters of the original study.
    (B) Cell-cycle phases in their biological order; arc lengths follow the measured phase angles.
    (C) Spliced expression of the genes scaled to $[0,1]$ and ordered by peak phase.
    (D) Transport plan $\bP$ for $\alpha=0.5$.
    (E) Plan mass per step between clusters (middle excluded).
    (F) One step displacement $\mathcal{L}_\pi\bv$ of each cell, coloured by length.
    (G) Streamlines of the smoothed displacement field.
    (H) The operator $\hat{\bA}_k$ for the 160 observables divided to gene group (S and G2/M) for both unspliced and spliced, and ordered in each category by the phase of the spliced peak.
    (I) $r\,(\hat{\bA}_k)_{ji}$ for each of the 240 relations $(i,j,r)\in\mathcal{R}$. 
    (J) Angular speed per cluster, with the mean speed $2\pi/T$ over cells, $T=15.8$ h. }
    \label{fig:cell-cycle}
\end{figure}

\paragraph{Cell-cycle dynamics.} Applying GHOST to the closed biological system of the cell cycle, we look at paired spliced/unspliced scRNA-seq data set of cycling human dermal fibroblasts \cite{Capolupo2022}. We focus on the $N=1137$ cells from the proliferative clusters annotated in the original study. The observables are the spliced and unspliced counts of 80 cell-cycle genes \cite{tirosh_s_g2m_marker}, making $n=160$. Projected onto the first two principal components, the cells form a ring (Figure~\ref{fig:cell-cycle} A). In this PC coordinate, the clusters in the original study follow each other in the biologically expected order G1, S, G2, M and back to G1 \cite{alberts_cell_cycle} (Figure~\ref{fig:cell-cycle} B). At the gene level, ordering genes by the phase of their spliced peak (Figure~\ref{fig:cell-cycle} C), we recognize marker genes of licensing, replication, G2 then mitosis in this order. Cluster labels and gene information combined therefore define a biological and interpretable order and direction around the ring corresponding to the cell cycle. We now try to recover this cycle with GHOST using only the per gene regulation from RNA velocity.

We ran GHOST on the PC plane with regulatory weight $\alpha=0.5$, $\epsilon=2.0$ and diagonal penalty being half of the maximum squared distance. Ordered by phase angle, the transport plan is a band with $91.5\%$ of the transported masses sitting above the diagonal (Figure~\ref{fig:cell-cycle} D), indicating a directional flow. Binning the plan by clusters (Figure~\ref{fig:cell-cycle} E), $59 - 80\%$ of the mass stays within the cluster. When the cells leave the cluster, they are biased in moving forward to the next cluster of the cell cycle. Plotting the expected one step displacement $\mathcal{L}_\pi \bv$ (Figure~\ref{fig:cell-cycle} F), the cells have a mean angular displacement of $10.6^\circ \pm 4.2^\circ$ per step, with $99.7 \%$ of cells making a forward step in a uniform direction around the ring. Smoothing these vectors gives a single circular flow through G1, G1/S, G2, M and M/G1 (Figure~\ref{fig:cell-cycle} G). Within the cell cycle, cells in the denser region move slower (Figure~\ref{fig:cell-cycle} H). The length of the one step displacement decreases with the local density of cells. The experimentally measured cycle length of $T=15.8$ hour \cite{lederer2024} sets the time scale for our absolute speed estimates within each cluster (Figure~\ref{fig:cell-cycle} J). Cells in G1, G1/S, M and M/G1 have angular speed of $0.43$--$0.44$ rad/h. Cells in the densest G2 cluster are slower at $0.30$ rad/h.

Since the signed regulations enter only as soft constraints, we check if $r(\hat\bA_k)_{ji}>0$ holds for each regulation $(i,j,r)\in\mathcal{R}$. For all 160 decay relations and 51 of the 80 splicing relations, the signs agree (Figure~\ref{fig:cell-cycle} I). In addition, $\hat\bA_k$ contains correlation between genes that the regulation relations do not prescribe. Ordering the observables by gene group and peak phase shows a noticeable block structure (Figure~\ref{fig:cell-cycle} H). Here, S-phase observables correlate positively with G2/M observables while G2/M observables correlate negatively on S observables. The explaination is that since $\hat\bA_k$ is dominated by the rotation of the expected biological direction we see in the PC plane, $(\hat\bA_k)_{ji}$ is approximately proportional to $\sin(\varphi_j-\varphi_i)$, where $\varphi_i$ and $\varphi_j$ are the peak phases of the predictor $i$ and the response $j$. Hence, $(\hat\bA_k)_{ji}$ is positive when the response peaks after the predictor, as G2/M genes do after S genes, and negative vice versa.  To test that the direction indeed comes from the regulatory network, we set $\alpha = 0$. The one step displacement are about 10 times shorter in median length and point to local cluster centres. The mean angular step is $0.01^\circ$ and $50.0\%$ of the plan mass goes to cells ahead in phase.

We also test how the inferred cell-cycle direction changes when we vary the number of principal components (Table~\ref{tab:pca-sensitivity}) or randomize the 80 non-decay relations (Table~\ref{tab:fixed-decay}). Increasing $k$ from 2 to 10 reduces forward cells from 99.7\% to 54.3\% and forward mass from 91.5\% to 52.5\%, suggesting that the cell-cycle directional signal is most clearly captured by the first two principal components. With the decay relations fixed, median forward mass is 79.6\% for permuted spliced targets, 56.8\% for arbitrary positive relations, and 49.9\% for arbitrary relations with random signs. These results suggest that using the correct biological regulatory relations recovers the cell-cycle direction more strongly than the randomized relations typically do.-

\section{Discussion}
\label{sec:discussion}
In mature multicellular systems, biological dynamics are largely sitting in homeostasis, while occasionally disrupted by development, disease or recovery. The mathematical model in this paper gives a new option to infer the measure-preserving dynamics of a system in homeostasis captured by a single snapshot of data. We model the dynamics as a stationary Markov process. Since stationarity alone does not determine dynamics, we utilise gene regulation relationships as additional biological information. The principle of least effort then frames the inference of the dynamics into an optimal transport problem. Finally, projecting the discrete-time generator onto the measured observables makes the interactions linear in the transport plan, so the signs of regulations can enter the transport cost directly. 

On synthetic examples, the regulatory term oriented a consistent circulation and recovered the relation between sampling density and speed. Moreover, the nirvana state localised birth and death in the open system of the semi-annulus. In the cycling human fibroblasts, using only signs from RNA splicing and decay as regulatory input, the inferred mean displacement aligns with the expected cell-cycle direction for 99.7\% of cells. On a simulated Waddington landscape, a graph-based Hodge decomposition of transition log-ratios separates circulation from progression and identifies two branches of the pair of pants. %

Several limitations should be considered when interpreting the result of our model. Firstly, the inferred transport plan depends on the set of regulatory relations $\mathcal{R}$, which is only partially known.  Secondly, knowledge of gene regulation enters the optimal transport problem only as a soft constraint. Hence the resulting transfer plan may not satisfy all signed relationships, as seen in the fibroblast data. On the other hand, imposing the regulations as hard constraints leads to additional problems. With strict inequalities a solution to the optimal transport may not be feasible, while with weak inequalities the optimal solution may sit on the boundary where the interaction coefficient are zero or close to zero. Thirdly, the dissimilarity cost depends on the chosen dimension of embedding and the transport plan depends on hyper-parameters $\alpha, \rho, \epsilon$ and $m_\dagger$. Finally, a Markov step has no intrinsic time scale. Determining the absolute speed of biological dynamics, such as the angular speed around the cell-cycle, requires additional information like the measured cell-cycle length. %

Overall, this paper provides a proof of concept for integrating regulatory relations and biological knowledge directly into optimal transport costs. The long-term vision for this paradigm is to use in silico experiments to predict how genetic perturbations to regulatory networks affect homeostatic dynamics.

\clearpage
\appendix
\section{Robustness analyses}

\begin{table}[htbp]
    \centering
    \captionsetup{font=small}
    \caption{\textbf{Sensitivity of cell-cycle direction to the number of principal components.}}
    \label{tab:pca-sensitivity}
    \small
    \setlength{\tabcolsep}{3pt}
    \renewcommand{\arraystretch}{1.12}
    \begin{tabular*}{\linewidth}{@{\extracolsep{\fill}}rcccc@{}}
        \toprule
        PCs & Variance & Forward & Forward & Mean angular \\
        $k$ & explained (\%) & cells (\%) & mass (\%) & step ($^\circ$) \\
        \midrule
        $2$  & $34.1$ & $99.7$ & $91.5$ & $10.62$           \\
        $3$  & $37.2$ & $72.1$ & $65.0$ & $\phantom{0}3.33$ \\
        $5$  & $40.8$ & $59.5$ & $58.1$ & $\phantom{0}2.78$ \\
        $10$ & $45.4$ & $54.3$ & $52.5$ & $\phantom{0}0.88$ \\
        \bottomrule
    \end{tabular*}
    \par\medskip
    \begin{minipage}{\linewidth}
        \small
        We fit each plan to the same $1{,}137$ fibroblasts using the first $k$ principal components,
        the original 80 splicing relations and all 160 decay relations ($\alpha=0.5$, $\varepsilon=2$).
        For each $k$, we recompute the squared distances $D$, the regulatory compatibility matrix,
        its scale $s$ and the self-transport penalty $\rho=\max_{a,b}D_{ab}/2$.
        \par\smallskip
        In the PC1--PC2 plane, the shorter arc from the S centroid to the G2/M centroid defines
        the forward direction. \emph{Forward cells} is the percentage of cells with a positive
        predicted angular step. \emph{Forward mass} is the percentage of transport mass sent
        to targets strictly between $0^\circ$ and $180^\circ$ ahead.
    \end{minipage}
\end{table}

\begin{table}[htbp]
    \centering
    \captionsetup{font=small}
    \caption{\textbf{Randomization of 80 regulatory relations with all 160 decay relations fixed.}}
    \label{tab:fixed-decay}
    \small
    \setlength{\tabcolsep}{3pt}
    \renewcommand{\arraystretch}{1.12}
    \begin{tabular*}{\linewidth}{@{\extracolsep{\fill}}lccc@{}}
        \toprule
        & Forward & Forward & Runs going \\
        Remaining 80 relations & cells (\%) & mass (\%) & forward \\
        \midrule
        Original biological relations     & $99.7$ & $91.5$ & ---       \\
        Permuted spliced targets          & $99.3$ & $79.6$ & $999/999$ \\
        Arbitrary positive relations      & $85.0$ & $56.8$ & $730/999$ \\
        Arbitrary relations, random signs & $47.1$ & $49.9$ & $494/999$ \\
        \bottomrule
    \end{tabular*}
    \par\medskip
    \begin{minipage}{\linewidth}
        \small
        We use two principal components ($\alpha=0.5$, $\varepsilon=2$) and recompute $s$ and the
        transport plan for each network. Permutations shuffle the spliced targets among unspliced
        sources. For arbitrary relations, we draw 80 distinct directed links between different
        variables. Random signs are independent and equally likely to be positive or negative.
        \par\smallskip
        The first row reports a single fit. Each subsequent row reports the median of each
        percentage over 999 runs. A run goes forward if its forward mass exceeds $50\%$.
    \end{minipage}
\end{table}
\clearpage
\printbibliography

\bigskip \medskip

\noindent
\footnotesize {\bf Authors' addresses:}

\noindent Heather A.\ Harrington, CSBD / MPI-CBG / TU Dresden / University of Oxford \hfill \url{harrington@mpi-cbg.de}

\noindent Asgar Jamneshan, CSBD / MPI-CBG / TU Dresden \hfill \url{asgar.jamneshan@tu-dresden.de}

\noindent Leyi Jiang, CSBD / MPI-CBG / TU Dresden \hfill \url{ljiang@mpi-cbg.de}

\noindent Martin Keller-Ressel, TU Dresden \hfill \url{martin.keller-ressel@tu-dresden.de}

\noindent Kelly Maggs, University of Oxford,  CSBD / MPI-CBG / TU Dresden\hfill \url{kelly.maggs@maths.ox.ac.uk}

\noindent Maximilian Wiesmann, CSBD / MPIPKS / MPI-CBG / TU Dresden \hfill \url{wiesmann@pks.mpg.de}

\end{document}